\documentclass[11pt]{amsart}
\usepackage{amsmath,amsthm,amssymb,mathrsfs}
\usepackage[a4paper,left=27mm,right=35mm,top=27mm,bottom=27mm,marginparwidth=27mm,marginparsep=4mm]{geometry}
\usepackage[colorlinks=true,linkcolor=black,citecolor=black,urlcolor=blue]{hyperref}
\usepackage{microtype}
\numberwithin{equation}{section}
\newtheorem{theorem}{Theorem}[section]
\newtheorem{definition}[theorem]{Definition}
\newtheorem{proposition}[theorem]{Proposition}
\newtheorem{corollary}[theorem]{Corollary}
\newtheorem{lemma}[theorem]{Lemma}
\theoremstyle{definition}
\newtheorem{remark}[theorem]{Remark}
\DeclareMathOperator{\tr}{tr}
\DeclareMathOperator{\diver}{div}

\newcommand{\R}{\mathbb R}
\newcommand{\dd}{\,d}
\newcommand{\om}{\omega_{n-1}}
\newcommand{\mADM}{m_{\mathrm{ADM}}}
\newcommand{\miso}{m_{\mathrm{iso}}}
\newcommand{\F}{\mathcal F}
\newcommand{\Sc}{\mathcal S}
\newcommand{\HH}{\mathcal H}
\title{Isoperimetry for asymptotically flat $n$-manifolds with positive mass}
\author{Haobin Yu}
\address{
	School of Mathematics, Hangzhou Normal University, Hangzhou, 311121, P. R. China
}
\email{yhbmath@hznu.edu.cn}
\date{}
\begin{document}
\begin{abstract}
Let $(M^n,g)$ be an asymptotically flat manifold of dimension $n\geq4$ and with positive ADM mass. Let $m_{iso}(M^n,g)$ be the isoperimetric mass of $(M^n,g)$ defined by
\eqref{eq:global-mass}. We prove that $m_{iso}(M^n,g)=m_{ADM}$.
Under $C^3$ asymptotic flatness and $R_g=o(|x|^{-n})$, we show that every sufficiently large isoperimetric region has smooth boundary and is bounded by a leaf of the canonical foliation constructed by Eichmair and Koerber~\cite{EK26a}. Our proof is based on an explicit expansion of the isoperimetric deficit, the quantitative isoperimetric inequality, and a flux identity in linearized harmonic gauge.
\end{abstract}
\maketitle

\section{Introduction}

Let $(M^n,g)$ be a complete Riemannian manifold. For a Borel set $\Omega\subset M$ of finite perimeter, let $|\Omega|_g$ denote its Riemannian volume and let
 $P_g(\Omega)=\HH_g^{n-1}(\partial^*\Omega)$
denote its perimeter, where $\partial^*\Omega$ is the reduced boundary. The isoperimetric profile of $(M,g)$ is defined by
\begin{equation}\label{eq:profile}
 A(V)=\inf\{P_g(\Omega):\Omega\subset M\text{ is bounded and of finite perimeter},\ |\Omega|_g=V\}.
\end{equation}
A set attaining this infimum is called an \emph{isoperimetric region}; its boundary is an \emph{isoperimetric surface}. Establishing isoperimetric inequalities and describing their equality cases are basic problems in Riemannian geometry. We refer to~\cite{Kle92,Mor03,MJ00,Oss78,Rie10,Rie23,Ros05} for background, and to~\cite{Cho16,CESZ19} for related results in asymptotically hyperbolic manifolds.

In this paper, we study  isoperimetry in asymptotically flat $n$-manifolds with positive ADM mass. A smooth, connected, complete Riemannian $n$-manifold $(M^n, g)$ is said to be $C^k$ \emph{asymptotically flat} at rate $\tau$ if there is a compact subset $K \subset M$ and a diffeomorphism 
\begin{align} \label{eq:chartatinfinity}
\Psi:M \setminus K \longrightarrow \{ x \in \mathbb{R}^n : |x| > 1/2\}
\end{align}
with 
\begin{align} \label{eq:AF}
g_{ij} = \delta_{ij} + \sigma_{ij} \qquad \text{ where } \qquad |x|^{|\alpha|}|(\partial^{\alpha} \sigma_{ij}) (x)| = O(|x|^{-\tau}) \quad \text{ as } \quad |x| \to \infty
\end{align}
for some $\tau > (n-2)/2$ and all multi-indices  $\alpha$ with $|\alpha| \leq k$. 
Throughout the paper, for any region $\Omega\subset M$, we identify $\Omega\setminus K$ with its coordinate image
$\Psi(\Omega\setminus K)\subset\mathbb R^n$.
Given $r \geq 1$, we use $S_r$ to denote the surface in $M$ that corresponds to the centered coordinate sphere $\{x \in \mathbb{R}^n : |x| = r\}$ in the \emph{chart at infinity} \eqref{eq:chartatinfinity}. We let $B^M_r$ denote the bounded open region in $M$ that is enclosed by $S_r$. 
We always assume that $R_g\in L^1(M,g)$. 
The ADM mass~\cite{ADM} of $(M^n,g)$ is given by
\begin{equation}\label{eq:adm}
 \mADM=\frac1{2(n-1)\om}\lim_{r\to\infty}
 \int_{S_r}(\partial_j\sigma_{ij}-\partial_i\sigma_{jj})\nu^i\dd S.
\end{equation}

Bray~\cite{Bra} characterized the isoperimetric regions homologous to the horizon in the spatial Schwarzschild three-manifold. Bray and Morgan~\cite{BM} extended the comparison argument to higher-dimensional Schwarzschild manifolds and to other rotationally symmetric metrics. In asymptotically Schwarzschild three-manifolds with positive mass, Huisken and Yau~\cite{HY96} constructed a foliation by volume-preserving stable constant mean curvature (CMC) spheres. Bray conjectured that sufficiently large leaves are isoperimetric. Eichmair and Metzger~\cite{EM131} confirmed this conjecture, and subsequently established an all-dimensional result under Schwarzschild asymptotics~\cite{EM132}. These results use the Schwarzschild structure of the leading metric term.

To study the isoperimetric properties of 3-manifolds with general asymptotics,
Huisken~\cite{Hui06,Hui09}  introduced the concepts of quasilocal and global isoperimetric mass and  conjectured that
the isoperimetric mass  agrees with ADM mass for asymptotically flat three-manifolds with nonnegative
scalar curvature. Jauregui and Lee~\cite{JL} gave a detailed proof of this equality following Huisken's approach.
Building on this notion, in joint work with Chodosh, Eichmair, and Shi~\cite{CESY}, we established a sharp  isoperimetric inequality for such manifolds and showed that,
when the ADM mass is positive, large isoperimetric surfaces must be leaves of the canonical CMC foliation constructed by Nerz~\cite{Ner}.
We recall the definitions and relevant mass comparison results in Appendix~\ref{app:mass}. In~\cite{Yu}, the author gave an alternative proof of the corresponding uniqueness result under a suitable decay assumption on the scalar curvature, without requiring it to be nonnegative.

These results suggest that positive mass determines the large-scale isoperimetric structure even in the absence of asymptotic symmetry. Our first theorem identifies the mass detected by large regions in dimensions $n\geq4$.

\begin{theorem}\label{thm:mass}
Let $(M^n,g)$ be a $C^2$ asymptotically flat manifold with $n\geq 4$  and with $\mADM>0$. Then
\begin{equation}\label{eq:iso=adm}
 \miso(M^n,g)=\mADM,
\end{equation}
where the definition of $m_{iso}(M^n,g)$ is given by \eqref{eq:global-mass}.
\end{theorem}

For asymptotically flat $n$-manifolds with positive mass, the existence of large isoperimetric regions was established by Carlotto, Chodosh, and Eichmair~\cite[Theorem 1.12]{CCE} using their horizon-boundary convention.
Their proof also applies when $\partial M=\varnothing$.
\begin{theorem}[Large-volume existence]\label{thm:existence}
Under the hypotheses of Theorem~\ref{thm:mass}, there is an isoperimetric region of volume $V$ for every sufficiently large $V$. Its boundary is smooth away from a closed singular set of Hausdorff dimension at most $n-8$, and is therefore smooth if $n\leq7$.
\end{theorem}

In dimensions $4\leq n\leq7$, Eichmair and Koerber~\cite{EK26b} proved a divergence result for large isoperimetric hypersurfaces under nonnegative scalar curvature and stronger asymptotic decay. Using the method of Lyapunov--Schmidt reduction, they also constructed a canonical CMC foliation for general asymptotically flat metrics in all dimensions~\cite{EK26a}.
\begin{theorem}[Eichmair--Koerber]\label{thm:foliation}
Let $(M^n,g)$ be $C^3$ asymptotically flat with $\mADM>0$ and $R_g(x)=o(|x|^{-n})$. Then there is a distinguished family of smooth stable CMC spheres that forms a foliation of the
complement of a compact subset of $M$.
\end{theorem}
Our second theorem characterizes these leaves by the global isoperimetric problem.

\begin{theorem}\label{thm:isoperi}
Let $(M^n,g)$, $n\geq 4$, satisfy the hypotheses of Theorem~\ref{thm:foliation}.
Then there exists $V_0>0$ such that, for every $V\geq V_0$, there is a unique isoperimetric region of volume $V$, up to sets of measure zero. Its entire boundary is smooth and coincides with a leaf of the canonical foliation.
\end{theorem}
\begin{remark}
    Under their asymptotic hypotheses, Eichmair and Koerber~\cite[Proposition 23]{EK26a} proved that, in dimensions $3\leq n\leq7$, sufficiently large isoperimetric hypersurfaces enclosing a centered ball of radius comparable to their area radius belong to the canonical CMC foliation.
Our contribution is to remove this a priori enclosure condition and establish the corresponding characterization in all dimensions $n\geq4$.
\end{remark}
\paragraph{\textbf{Outline of the proof}.}
Fix a smooth metric $\tilde g$ on $\mathbb R^n$ that agrees
with $g$  outside $B^M_1$. By establishing an integration-by-parts identity for
coordinate balls in $(\mathbb R^n,\tilde g)$
(Proposition~\ref{prop:ball-identity}),we can show
 $m_{\mathrm{iso}}(M,g)\geq m_{\mathrm{ADM}}$
(Corollary~\ref{cor:balls}).
To prove the reverse inequality, let $\{\Omega_i\}$ be a
sequence of isoperimetric regions in $(M,g)$ with
$|\Omega_i|_g\to\infty$, and let $E_i$ be the corresponding
modified regions defined in~\eqref{eq:coordinate-region}.
Let $r_i$ denote the Euclidean volume radius of $E_i$, and
define its Euclidean perimeter deficit by
\[
 \Delta_i=P_\delta(E_i)-\omega_{n-1}r_i^{n-1}.
\]
The following estimate compares the isoperimetric deficit of
$\Omega_i$ with the contribution of the Euclidean comparison ball
$B_{r_i}(a_i)$:
\begin{equation}\label{eq:intro-key}
 \frac{F_g(\Omega_i)}{r_i^2}+\frac{\Delta_i}{nr_i}
 \leq\frac1{4(n-1)}\int_{\R^n}
 \left(1-\frac{|x-a_i|^2}{r_i^2}\right)_+\rho(x)\dd x
 +o(1).
\end{equation}
Here $F_g(\Omega_i)$ is the isoperimetric deficit of $\Omega_i$, and
 $\rho=\diver\diver\sigma-\Delta\tr\sigma$
is the scalar curvature linearized at $\delta$ in the direction $\sigma$.
 By the divergence theorem and the definition of the
ADM mass, we have
\[
    \int_{\R^n}\rho\,dx
    =2(n-1)\omega_{n-1}m_{\mathrm{ADM}}.
\]
 
There are two main ingredients in proving~\eqref{eq:intro-key}.
First, the strong quantitative isoperimetric inequality of Fusco and
Julin~\cite{FJ}, building on~\cite{FMP08}, compares $E_i$ with an
optimally chosen coordinate ball $B_{r_i}(a_i)$ of the same Euclidean
volume. It controls both their symmetric difference and the deviation
of the outward unit normal from the radial direction in terms of the
Euclidean perimeter deficit $\Delta_i$; see Lemma~\ref{lem:FJ}.
A volume-preserving deformation first shows that the isoperimetric
regions are connected. The monotonicity formula then gives a uniform
diameter bound for $E_i$. Combined with Lemma~\ref{lem:FJ}, this bound
yields the stronger normal estimate in Lemma~\ref{lem:improved}.

For the second ingredient, we write $\sigma=h+\mathcal L_X\delta$,
where the smooth vector field $X$ is chosen so that
$\diver h=\tfrac12D\tr h$. The first-variation formula and the
mean curvature estimate in Lemma~\ref{lem:H} imply that
$\F_{E_i}(\mathcal L_X\delta)=o(r_i^2)$. Proposition~\ref{prop:flux-identity}
expresses $\F_{E_i}(h)$ as an integral over $E_i$ involving $D\tr h$,
together with a boundary term. The stronger normal estimate bounds
the latter by $\varepsilon r_i\Delta_i+o(r_i^2)$ for each fixed
$\varepsilon>0$. Since $-\Delta\tr h=2\rho$, the Newtonian potential
representation shows that replacing $E_i$ by $B_{r_i}(a_i)$ in the
interior integral changes it by $o(r_i^2)$. Absorbing the boundary
error into the negative perimeter-deficit term in
Lemma~\ref{lem:expansion} gives~\eqref{eq:intro-key}.

Since isoperimetric regions maximize the quasi-local isoperimetric
mass at fixed volume, the desired upper bound for arbitrary
exhaustions follows from the convergence of this mass to the ADM
mass along isoperimetric regions as the volume tends to infinity. Combining this upper bound with Corollary \ref{cor:balls}, we obtain
Theorem \ref{thm:mass}.

To pass from centering to uniqueness, we apply Allard's regularity
theorem~\cite{Allard72} to the rescaled boundaries, followed by elliptic estimates for the CMC equation. This gives a boundary component $\Gamma_i$ whose rescaling is a small $C^{2,\alpha}$
graph over the unit sphere, including when $n\geq8$.
The previously established connectedness of $\Omega_i$ implies that any remaining boundary lies inside the region enclosed by $\Gamma_i$. Filling the corresponding cavities would increase
the volume and decrease the perimeter, contradicting the strict
monotonicity of the isoperimetric profile at large volumes.
Thus, $\Gamma_i$ is the entire boundary of $\Omega_i$.
Finally, we place $\Gamma_i$ in the family obtained by the
Lyapunov--Schmidt reduction of Eichmair and Koerber~\cite{EK26a}.
The strict convexity of the reduced area functional identifies it
with a canonical leaf. Since the volume enclosed by the canonical
leaves is strictly increasing along the foliation, the isoperimetric
region is unique for every sufficiently large volume.

The paper is organized as follows. Section~2 analyzes the
isoperimetric deficit of coordinate balls; In section~3, we establish
geometric estimates for large isoperimetric regions; 
We derive the main deficit estimate in Section~4 and give the proof of main theorems in Section~5.
\section*{Acknowledgements}
The author is supported by the National Natural Science Foundation
of China (Grant No.~12531002). The author sincerely thanks Jintian Zhu for helpful discussions.
\section*{Declaration of AI usage}
The main mathematical ideas are due to the author. The author used ChatGPT (Astra 6.2) to help derive the identity~\eqref{eq:ball-identity},
which plays a key role in the proof. It was also used to check references and improve the clarity of the exposition. It was only after completing this work that the author learned from colleagues that ChatGPT had generated a proof along similar lines on September~25, 2026.
The author takes full responsibility for the mathematical content.
\section{The isoperimetric deficit of coordinate balls}
Fix a smooth metric $\tilde g$ on $\R^n$ such that $\tilde{g}=g$ outside $B^M_1$.
We still use the notation $\tilde g=\delta+\sigma$ with $\sigma$
denoting a smooth symmetric $(0,2)$-tensor on $\R^n$,
which agrees with the metric perturbation in~\eqref{eq:AF}
outside $B^M_1$.
Throughout, $dx$ and $dS$ denote the Euclidean volume and area measures, respectively, and $\nu$ denotes the outward Euclidean unit  normal. Unless otherwise specified, all differential operators ($D$, $\Delta$, and $\operatorname{div}$), as well as traces and contractions, are understood with respect to the Euclidean metric $\delta$.
For any other metric $h$, we use $dV_h$ and $d\mu_h$ to denote the corresponding volume and area measures, respectively, and $\nu_h$ to denote the corresponding outward unit  normal. Differential operators with respect to $h$ are indicated by an $h$ subscript.
The scalar curvature of $\tilde{g}$  is given by
\[
 R_{\tilde g}=\Sc(\sigma)+O(|\sigma||D^2\sigma|+|D\sigma|^2),
\]
where $\Sc$  denotes the linearization of the scalar curvature operator at the flat metric, i.e., 
\[
\Sc (k):=-\Delta (\tr k)+\diver(\diver k)\ \ \text{for}\ \ \
(0,2)-\text{tensor}\ k.
\]
 Since $R_g\in L^1$ and $\tilde{g}=g$ outside some  compact set,  by the divergence theorem,
\begin{equation}\label{eq:rho}
 \rho:=\Sc(\sigma)\in L^1(\R^n),\qquad
 \int_{\R^n}\rho\dd x=2(n-1)\om\mADM.
\end{equation}
Given a symmetric tensor $k$ and a bounded region $E\subset\R^n$ with $|E|=\om r^n/n$, define
\begin{align*}
 \F_E(k)&=\frac12\int_E\tr k\dd x
 -\frac{r}{2(n-1)}\int_{\partial^*E}(\tr k-k(\nu,\nu))\dd S.
\end{align*}
The following integration-by-parts identity is the starting point for the mass calculation.
\begin{proposition}\label{prop:ball-identity}
For every smooth symmetric $(0,2)$ tensor $k$,
\begin{equation}\label{eq:ball-identity}
 \F_{B_t(\theta)}(k)=\frac1{4(n-1)}\int_{B_t(\theta)}(t^2-|x-\theta|^2)\Sc(k)\dd x.
\end{equation}
\end{proposition}
\begin{proof}
Let $f=t^2-|x-\theta|^2$. Then $D^2f=-2\delta$, $\Delta f=-2n$, and
\[
 f=0,\qquad Df=-2t\nu\quad\text{on }\partial B_t(\theta).
\]
By integrating by parts, we have
\begin{align*}
 \int_{B_t(\theta)}f\partial_i\partial_jk_{ij}\dd x
 &=\int_{B_t(\theta)}\partial_i(f\partial_jk_{ij})\dd x
   -\int_{B_t(\theta)}\partial_if\partial_jk_{ij}\dd x\\
 &=-\int_{B_t(\theta)}\partial_j(\partial_if\,k_{ij})\dd x
   +\int_{B_t(\theta)}\partial_j\partial_if\,k_{ij}\dd x\\
 &=2t\int_{\partial B_t(\theta)}k(\nu,\nu)\dd S
   -2\int_{B_t(\theta)}\tr k\dd x.
\end{align*}
Similarly,
\begin{align*}
 \int_{B_t(\theta)}f\Delta\tr k\dd x
 &=-\int_{B_t(\theta)}Df\cdot D\tr k\dd x\\
 &=-\int_{\partial B_t(\theta)}\partial_{\nu}f\tr k\dd S
   +\int_{B_t(\theta)}\Delta f\tr k\dd x\\
 &=2t\int_{\partial B_t(\theta)}\tr k\dd S
   -2n\int_{B_t(\theta)}\tr k\dd x.
\end{align*}
Subtracting the two identities and dividing by $4(n-1)$ yields~\eqref{eq:ball-identity}.
\end{proof}
\begin{remark}
    The weight in the integrand captures the position and scale of the coordinate ball, while $\mathcal{S}(k)$, 
    when evaluated at $k=\sigma$, gives
    the linearized scalar curvature,  whose integral over $\mathbb{R}^n$ is proportional to the ADM mass. This representation separates the geometric parameters of the ball from the mass distribution and imposes no restriction on the ball’s position.
\end{remark}
We use the following expansions of the volume and area
  elements; see \cite[Lemmas 45 and 46]{EK26a}.
\begin{lemma}\label{lem:elements}
\begin{align}\label{eq:elements}
 dV_{\tilde g}&=\left(1+\tfrac12\tr\sigma+O(|\sigma|^2)\right)dx,\notag\\
 d\mu_{\tilde g}&=\left(1+\tfrac12(\tr\sigma-\sigma(\nu,\nu))+O(|\sigma|^2)\right)dS.
\end{align}
\end{lemma}
 For convenience, we introduce a smooth function
 \[
 \Phi(P)=n^{-1}\om^{-1/(n-1)}P^{n/(n-1)}.
 \]
For a bounded finite-perimeter set $E$, we define its  isoperimetric deficit by
\begin{equation}\label{eq:def-F}
 F_{\tilde g}(E)=|E|_{\tilde g}-\Phi(P_{\tilde{g}}(E))=|E|_{\tilde g}-n^{-1}\om^{-1/(n-1)}P_{\tilde g}(E)^{n/(n-1)}.
\end{equation}
The same definition applies to regions in $M$, with $g$ in place of $\tilde g$. 

\begin{lemma}\label{lem:ball-limit}
Let $t_i\to\infty$ and $\theta_i/t_i\to\zeta\in\R^n$. Then
\begin{equation}\label{eq:ball-limit}
 \frac{F_{\tilde g}(B_{t_i}(\theta_i))}{t_i^2}
 \longrightarrow\frac{\om}{2}\mADM(1-|\zeta|^2)_+.
\end{equation}
\end{lemma}
\begin{proof}
By \eqref{eq:elements}, we have
\[
\begin{split}
    |B_t(\theta)|_{\tilde{g}}
    &=\int_{B_t(\theta)}\left(1+\frac{1}{2}\tr\sigma+O(|\sigma|^2)\right)dx\\
   &=n^{-1}\omega_{n-1}t^n+\frac{1}{2}\int_{B_t(\theta)}\tr\sigma dx+o(t^2) 
\end{split}
\]
and
\[
\begin{split}
  P_{\tilde{g}}(B_t(\theta))
  &= \int_{\partial B_t(\theta)}\left(1+\frac{1}{2}(\tr\sigma-\sigma(\nu,\nu))+O(|\sigma|^2)\right)dS\\
  &=\omega_{n-1}t^{n-1}+\int_{\partial B_t(\theta)}\frac{1}{2}(\tr\sigma-\sigma(\nu,\nu))dS+o(t),
\end{split}
\]
where we have used the fact that for $t\geq1$ it holds
\begin{equation}\label{eq:ball-weights}
   \begin{split}
 \int_{B_t(\theta)}(1+|x|)^{-a}\dd x\leq & C_a t^{n-a},\ \ \ \ \ 0<a<n\\
 \int_{\partial B_t(\theta)}(1+|x|)^{-a}\dd S\leq & C_a t^{n-1-a},\ \ 0<a<n-1.
 \end{split} 
\end{equation}
Substitution and Taylor expansion give
\begin{align*}
 F_{\tilde g}(B_t(\theta))
 &=\frac12\int_{B_t(\theta)} \tr\sigma\dd x
   -\frac{t}{2(n-1)}\int_{\partial B_t(\theta)}(\tr\sigma-\sigma(\nu,\nu))\dd S
   +o(t^{2})\\
 &=\F_{B_t(\theta)}(\sigma)+o(t^{2}).
\end{align*}
By~\eqref{eq:ball-identity}, we have
\[
 \frac{F_{\tilde g}(B_t(\theta))}{t^2}
 =\frac1{4(n-1)}\int_{\R^n}
 \left(1-\frac{|x-\theta|^2}{t^2}\right)_+\rho(x)\dd x+o(1).
\]
For each fixed $x$, the weight converges to $(1-|\zeta|^2)_+$. Then ~\eqref{eq:ball-limit} follows from  dominated convergence and~\eqref{eq:rho}.
\end{proof}

\begin{corollary}\label{cor:balls}
Centered coordinate balls satisfy $\miso(B_R^M)\to\mADM$, and hence $\miso(M,g)\geq\mADM$.
\end{corollary}
\begin{proof}
For all large $R$, 
\[P_g(B_R^M)=P_{\tilde g}(B_R)=\om R^{n-1}(1+o(1)),
\]
whereas the two volumes differ by a fixed constant. Applying Lemma~\ref{lem:ball-limit} with $\theta=0$  gives
\[
 F_g(B_R^M)=\frac{\om}{2}\mADM R^2+o(R^2).
\]
Substitution in the mass normalization of Appendix~\ref{app:mass} proves the first assertion.
The centered coordinate balls form an exhaustion,
so they also give the global lower bound.
\end{proof}

\section{Properties of large isoperimetric regions}
In this section we collect some geometric properties of large isoperimetric regions and establish the estimates needed to expand the isoperimetric deficit of an arbitrary large isoperimetric region. 

We always take the standard open representative of each
isoperimetric region.
Let $\{\Omega_i\}$ be a sequence of bounded isoperimetric regions in $(M^n,g)$ with $V_i:=|\Omega_i|_g\to\infty$.
Define $E_i\subset\R^n$ by
\begin{equation}\label{eq:coordinate-region}
 E_i=
 \begin{cases}
  \Omega_i,&\Omega_i\cap B^M_{R_0}=\varnothing,\\
  (\Omega_i\setminus B^M_{R_0})\cup  B_{R_0}(0),
       &\Omega_i\cap B^M_{R_0}\ne\varnothing.
 \end{cases}
\end{equation}
 For every fixed compact set $K_1\subset M$, the standard
cut-and-paste comparison  gives $
 P_g(\Omega_i;K_1)\le C_{K_1}$.
 Then
\begin{equation}\label{eq:core-errors}
 V_i=|E_i|_{\tilde g}+O(1),\qquad
 P_g(\Omega_i)=P_{\tilde g}(E_i)+O(1).
\end{equation}
Set
\begin{equation}\label{eq:radii}
 \Sigma_i=\partial^*E_i,\quad
 r_i=\left(\frac{n|E_i|}{\om}\right)^{1/n},\quad
 p_i=P_\delta(E_i),\quad \Delta_i=p_i-\omega_{n-1}r_i^{n-1}\geq0.
\end{equation}
The last inequality is the Euclidean isoperimetric inequality. Uniform comparability of the two metrics and the coordinate-ball upper bound imply
\begin{equation}\label{eq:rough-scales}
 r_i\asymp V_i^{1/n},\qquad r_i\to\infty,\qquad p_i\leq Cr_i^{n-1}.
\end{equation}
From now on,  we fix a number $\beta$ satisfying
\begin{equation}\label{eq:beta}
 \frac{n-2}{2}<\beta<\min\{\tau,(n-1)/2\}.
\end{equation}
Thus $\beta>1$, $2\beta<n-1$, $\beta<n-2$, and $n-2\beta<2$. We may use the weaker decay rate $\beta$ in all estimates below.
\begin{lemma}\label{lem:delta}
There is a constant $C$ such that $0\leq\Delta_i\leq Cr_i^{n-1-\beta}$.
\end{lemma}
\begin{proof}
By Lemmas~\ref{lem:elements} and~\ref{lem:decay},
\begin{equation}\label{eq:volume-area-expansion}
 V_i=\frac{\om}{n}r_i^n+O(r_i^{n-\beta}),\qquad
 P_g(\Omega_i)=p_i+O(r_i^{n-1-\beta}).
\end{equation}
Set $\alpha=(n-1)/n$ and $c_n=n^\alpha\om^{1/n}$. Then by Corollary \ref{cor:balls}, we have  
\[
P_g(\Omega_i)=A(V_i)\leq c_n(V_i)^{\alpha} \ \ \text{for}\ \  i\gg1.
\]It follows that
\begin{align*}
 p_i&\leq c_n\left(\frac{\om}{n}r_i^n+O(r_i^{n-\beta})\right)^\alpha
       +O(r_i^{n-1-\beta})\\
 &=\omega_{n-1}r_i^{n-1}\bigl(1+O(r_i^{-\beta})\bigr)^\alpha
       +O(r_i^{n-1-\beta})\\
 &\leq\omega_{n-1}r_i^{n-1}+Cr_i^{n-1-\beta}.
\end{align*}
Subtracting $\omega_{n-1}r_i^{n-1}$ gives the claim.
\end{proof}

The regular boundary of $\Omega_i$ has constant outward mean curvature, denoted by $H_i$. 
\begin{lemma}\label{lem:H}
For all sufficiently large $i$, we have
\begin{equation}\label{eq:H}
 H_i=\frac{n-1}{r_i}+O(r_i^{-1-\beta})>0.
\end{equation}
\end{lemma}
\begin{proof}
For a compactly supported smooth field $Z$ with flow $\Phi_t$, the first variations are
\begin{align*}
 \delta P_g(\Omega_i,Z)
 &=\left.\frac{d}{dt}\right|_{0}P_g(\Phi_t(\Omega_i))
 =\int_{\partial^*\Omega_i}\diver_{T,g}Z\dd\mu_g,\\
 \delta V_g(\Omega_i,Z)
 &=\left.\frac{d}{dt}\right|_{0}|\Phi_t(\Omega_i)|_g
 =\int_{\partial^*\Omega_i}g(Z,\nu_g)\dd\mu_g
 =\int_{\Omega_i}\diver_gZ\dd V_g.
\end{align*}
Volume-constrained minimality gives
\begin{equation}\label{eq:weak-cmc}
 \delta P_g(\Omega_i,Z)=H_i\delta V_g(\Omega_i,Z).
\end{equation}
Choose $R_i$ so that $\Omega_i\subset B^M_{R_i}$.
Fix $0\leq \eta \leq 1$ with  $\eta=0$ in $B^M_{R_0}$ and $\eta=1$ in $M\setminus B^M_{2R_0}$. Let $0\leq\zeta\leq 1$ satisfying
$\zeta=1$ in $[0,1]$, $\zeta=0$ in $[2,\infty)$ and define 
  $Z_i=\eta(x)\zeta(|x|/R_i)x$. Then in $\Omega_i\setminus B_{R_0}^M$ we have
\[
 \diver_g Z_i=n+O(|x|^{-\beta}),\qquad
 \diver_{T,g}Z_i=n-1+O(|x|^{-\beta}).
\]
The contributions from $B_{R_0}^M$ are uniformly bounded. By Lemma~\ref{lem:decay} and~\eqref{eq:volume-area-expansion},
\begin{align*}
 \int_{\Omega_i}\diver_gZ_i\dd V_g&=
 n|\Omega_i|_g+\int_{E_i} O(|x|^{-\beta})dx+O(1)\\
 &=\omega_{n-1}r_i^n+O(r_i^{n-\beta}).
\end{align*}
and
\begin{align*}
    \int_{\partial^*\Omega_i}\diver_{T,g}Z_i\dd\mu_g
    &=(n-1)p_i+O(1)+\int_{\Sigma_i}O(|x|^{-\beta})dS\\
 &=(n-1)\omega_{n-1}r^{n-1}_i+O(r_i^{n-1-\beta}).
\end{align*}
Substituting in~\eqref{eq:weak-cmc} gives
\[
 H_i=\frac{(n-1)\omega_{n-1}r_i^{n-1}+O(r_i^{n-1-\beta})}
 {\omega_{n-1}r_i^n+O(r_i^{n-\beta})}
 =\frac{n-1}{r_i}+O(r_i^{-1-\beta})>0,
\]
which proves \eqref{eq:H}.
\end{proof}
Let $U_i$ be an indecomposable component of $\Omega_i$ of
maximal volume. We use the indecomposable decomposition,
for which volumes and perimeters are additive.
\begin{proposition}\label{prop:component}
For all sufficiently large $i$, $\Omega_i=U_i$ up to a null set.
\end{proposition}

\begin{proof}
Set
\[
D_i=\Omega_i\setminus U_i,\qquad
q_i=|D_i|_g,\qquad
W_i=|U_i|_g.
\]
\emph{Step 1: Concentration in the largest component}. Set
$\alpha=(n-1)/n$ and $c_n=n^\alpha\om^{1/n}$.
The global isoperimetric inequality~\cite[Lemma E.4]{EM132} gives
\begin{equation}\label{eq:sobolev}
P_g(D)\geq c_M|D|_g^\alpha
\end{equation}
for every bounded finite-perimeter set $D$. By the asymptotic flatness of $(M^n ,g)$, we have
\begin{equation}\label{eq:asymp-lower}
P_g(D)\geq(c_n-o(1))|D|_g^\alpha
\qquad\text{as }|D|_g\to\infty.
\end{equation}
Let $v_{ij}$ be the volume of the indecomposable component of $\Omega_i$ and set
$W_i=\max_jv_{ij}$. Then 
\[
CV_i^\alpha
\geq P_g(\Omega_i)
\geq c_M\sum_jv_{ij}^\alpha
\geq c_MV_iW_i^{-1/n}.
\]
It follows that $W_i\geq cV_i$. If $W_i/V_i\to\theta\in(0,1)$ along a
subsequence, applying \eqref{eq:asymp-lower} to $U_i$ and
$D_i$, together with the profile upper bound, gives
\[
1\geq\theta^\alpha+(1-\theta)^\alpha>1.
\]
Consequently, $W_i/V_i\to1$ and $q_i=o(r_i^n)$.

\emph{Step 2: Construction of the deformation.} 
Choose a fixed nondecreasing smooth function $\eta$ with
$\eta=0$ on $[0,R]$, $\eta=1$ on $[2R,\infty)$, and $|\eta'|\le C/R$.
Choose a smooth function $\zeta$ with $0\le\zeta\le1$,
$\zeta=1$ on $[0,2]$, and $\zeta=0$ on $[3,\infty)$.
After increasing $L_i$, assume that $L_i>2R$ and
$\overline{U_i}\subset B_{L_i}^M$. Set
\[
 X_i=\eta(|x|)\zeta(|x|/L_i)x
\]
in the coordinate end and extend it by zero to $M$.
Then
\[
 \|\nabla^gX_i\|_{L^\infty(M)}\le C
\]
uniformly in $i$. Taking $R$ sufficiently large, we also have
\begin{equation}\label{eq: control X_i}
 \diver_gX_i\ge0\quad\text{on }B_{2L_i}^M,
 \qquad
 \diver_gX_i\ge n/2
 \quad\text{on }B_{2L_i}^M\setminus B_{2R}^M.   
\end{equation}
These fields are smooth and compactly supported, so their flows $\Phi_{i,t}$  exist for all
$t\in\mathbb R$. Since $X_i$ vanishes in $B^M_R$,
 $\Phi_{i,t}(B^M_R)=B^M_R$.
For any point $p\in U_i\setminus B^M_R$, set
$r_p(t)=|\Phi_{i,t}(p)|$. By the definition of $X_i$,
\[
\frac{d}{dt}r_p(t)
=\eta(r_p(t))\zeta(r_p(t)/L_i)r_p(t).
\]
It follows that
\[
e^{-|t|}r_p(0)\le r_p(t)\le e^{|t|}r_p(0).
\]
Recall that $U_i\subset B_{L_i}^M$. Then
\[
r_p(t)\le e^{t_0}L_i=\sqrt{2}\,L_i<2L_i
\qquad\text{whenever } |t|\le t_0:=\frac12\log 2.
\]
Consequently,
\[
\Phi_{i,t}(U_i)\subset B_{2L_i}^M
\qquad\text{for } |t|\le t_0.
\]
\emph{Step 3: Volume and perimeter estimates.}
Set
\[
U_{i,t}=\Phi_{i,t}(U_i),\qquad
v_i(t)=|U_{i,t}|_g,\qquad
p_i(t)=P_g(U_{i,t}).
\]
The first variation formulas for volume and perimeter give
\[
v_i'(t)=\int_{U_{i,t}}\operatorname{div}_gX_i\,dV_g,
\qquad
p_i'(t)=\int_{\partial^*U_{i,t}}
\operatorname{div}_{T,g}X_i\,d\mu_g.
\]
By Gronwall's inequality,
  \[v_i(t)\asymp W_i\asymp r_i^n,\quad
  p_i(t)\le C P_g(U_i)\le Cr_i^{n-1}.
  \]
  Note $\Phi_{i,t}(U_i)\subset B_{2L_i}^M$. It follows
 \[
 v_i'(t)\ge\frac n2\bigl(v_i(t)-|B_{2R}^M|_g\bigr)
           \ge\frac n4v_i(t)\ge cr_i^n.
\] 
Then for $t\in[0,t_0)$
\begin{equation}\label{eq:volume-correction}
\begin{aligned}
v_i'(t)
\geq cr_i^n,\ \ \ \  \ 
|p_i'(t)|\leq Cr_i^{n-1}.
\end{aligned}
\end{equation}
\emph{Step 4: Exclusion of the remaining components.}
Since $q_i=o(r_i^n)$, there exists $t_i\in[0,t_0]$ such that
\[
v_i(t_i)=V_i,\qquad
t_i\leq Cq_i/r_i^n.
\]
Minimality, perimeter additivity, and \eqref{eq:sobolev} now imply
\[
\begin{aligned}
c_Mq_i^\alpha
&\leq P_g(D_i)
=P_g(\Omega_i)-P_g(U_i)\\
&\leq p_i(t_i)-p_i(0)
\leq Cr_i^{n-1}t_i
\leq Cq_i/r_i.
\end{aligned}
\]
If $q_i>0$ along a subsequence, division by $q_i^\alpha$ gives
\[
0<c_M\leq C(q_i/r_i^n)^{1/n}\longrightarrow0,
\]
a contradiction. Thus $q_i=0$ for all sufficiently large $i$.
\end{proof}
The next lemma selects a comparison ball and controls two different errors. The symmetric-difference estimate will allow us to replace volume integrals over $E_i$ by integrals over that ball. The normal estimate is needed for boundary integrals, which are not controlled by convergence in volume alone. In Lemma~\ref{lem:improved} we strengthen the normal estimate using the diameter bound; that stronger form will control the boundary error in the harmonic-gauge flux identity in Section~4. Recall 
\[
0\leq\Delta_i=P_{\delta}(E_i)-\omega_{n-1}r_i^{n-1}\leq Cr_i^{n-1-\beta}.
\]
 We use the strong quantitative isoperimetric inequality of Fusco and Julin~\cite[Theorem 1.1]{FJ}, which in our setting takes the following form.
\begin{lemma}\label{lem:FJ}
There are centers $a_i\in\R^n$ and a dimensional constant $C$ such that, for $B_i=B_{r_i}(a_i)$ and $e_i=(x-a_i)/|x-a_i|$,
\begin{equation}\label{eq:FJ}
   \frac{|E_i\triangle B_i|}{r_i^n}
 \leq C\left(\frac{\Delta_i}{r_i^{n-1}}\right)^{1/2}\longrightarrow0, 
\end{equation}
and
 \begin{equation}\label{eq:normal on the boundary}
  \int_{\Sigma_i}|\nu-e_i|^2\dd S\leq C\Delta_i.   
 \end{equation}
\end{lemma}
Our next goal is the following coarse diameter bound.

\begin{proposition}\label{prop:diameter}
There is a constant $C$, independent of $i$, such that
$E_i\subset B_{Cr_i}(a_i)$ up to a null set.
\end{proposition}

Set $\widehat E_i=r_i^{-1}(E_i-a_i)$.
Lemma~\ref{lem:FJ} gives
\begin{equation}\label{eq:strict-BV}
\chi_{\widehat E_i}\longrightarrow\chi_{B_1(0)}
\quad\text{in }L^1(\R^n),
\qquad
P_\delta(\widehat E_i)\longrightarrow\om.
\end{equation}
Strict $BV$ convergence implies multiplicity-one convergence of
the boundary varifolds to $\partial B_1(0)$. Together with
convergence of the total perimeters, this yields
\begin{equation}\label{eq:tail}
P_\delta(E_i;\R^n\setminus B_{2r_i}(a_i))
=o(r_i^{n-1}).
\end{equation}
After passing to a subsequence, we consider  the rescaling
\[
\Psi_i(y)=
\begin{cases}
r_i y,&a_i/r_i\to\xi\in\R^n,\\
a_i+r_i y,&|a_i|/r_i\to\infty.
\end{cases}
\]
In the first case, set
$U=\R^n\setminus\{0\}$ and $S=\partial B_1(\xi)$;
in the second, set $U=\R^n$ and $S=\partial B_1(0)$.
Then $
g_i:=r_i^{-2}\Psi_i^*g\longrightarrow\delta
\quad\text{in }C^2_{\mathrm{loc}}(U)$,
and $S_i:=\Psi_i^{-1}(\Sigma_i)$ converges as a varifold to $S$
with multiplicity one. On compact subsets of $U$, these surfaces
are rescalings of the actual isoperimetric boundaries for large $i$,
and their generalized mean curvatures with respect to $g_i$ satisfy $
|\mathbf H_{g_i}|=r_iH_i\longrightarrow n-1$.
At each point of $S\cap U$, the smooth multiplicity-one limit and
this mean-curvature bound allow us to apply Allard's regularity
theorem~\cite{Allard72} on a sufficiently small fixed ball.
It gives single graphs with uniform $C^{1,\gamma}$ bounds.
The CMC equation and interior Schauder estimates then give
$C^{2,\alpha}$ graphical convergence on smaller balls, for some
fixed $0<\alpha<\gamma$.

Moreover, every compact subset of $U\setminus S$ is eventually
disjoint from the support of the boundary varifold.
Otherwise, set
$\mu_i=\HH^{n-1}\llcorner S_i$, we could find
$z_i\in\operatorname{spt}\mu_i$ with $z_i\to z\in U\setminus S$.
Choose $r>0$ such that
$\overline{B_{2r}(z)}\subset U\setminus S$.
Then  monotonicity formula and varifold convergence give 
\[
0<cr^{n-1}
\leq\mu_i(B_r(z_i))
\leq\mu_i(\overline{B_{2r}(z)})
\longrightarrow0,
\]
a contradiction. 
\begin{proof}[Proof of Proposition~\ref{prop:diameter}]
Suppose, after passing to a subsequence, that
\[
\frac{1}{r_i}
\operatorname*{ess\,sup}_{x\in E_i}|x-a_i|
\longrightarrow\infty.
\]
Passing to a further subsequence, we distinguish two cases.

\emph{Case 1: $|a_i|\leq Ar_i$ for some fixed $A$.}
Then there is a point
$z_i\in\operatorname{spt}
   (\HH^{n-1}\llcorner\Sigma_i)$
with
$|z_i-a_i|>(A+4)r_i$. 
It follows that
$B_{r_i}(z_i)\cap B_{2r_i}(a_i)=\varnothing$ and
$B_{r_i}(z_i)\cap B_{3r_i}(0)=\varnothing$.
After rescaling by $r_i$, the ambient
geometry is uniformly controlled and the mean curvature is
uniformly bounded by Lemma~\ref{lem:H},
 the monotonicity formula therefore gives
\[
\begin{aligned}
cr_i^{n-1}
&\leq\HH^{n-1}(\Sigma_i\cap B_{r_i}(z_i))\\
&\leq P_\delta(E_i;\R^n\setminus B_{2r_i}(a_i))
=o(r_i^{n-1}),
\end{aligned}
\]
contradicting \eqref{eq:tail}.

\emph{Case 2: $|a_i|/r_i\to\infty$.}
In the translated rescaling above,
the support conclusion implies that, for large $i$,
$\partial\widehat E_i$ avoids the connected annulus
$A=B_3(0)\setminus\overline{B_2(0)}$.
Hence $A$ lies either entirely inside or entirely outside
$\widehat E_i$, up to null sets.
The former is excluded by the $L^1$ convergence to $B_1(0)$.
Scaling back and using the connectedness of $\Omega_i$,
which meets $B_{2r_i}(a_i)$, we conclude that
$\Omega_i\subset B_{3r_i}(a_i)$ and $\Omega_i\cap B^M_{R_0}=\varnothing$
up to a null set.
By definition~\eqref{eq:coordinate-region},
we immediately have
$E_i\subset B_{3r_i}(a_i)$,
again contradicting the choice of the sequence.
\end{proof}

The diameter bound lets us replace the unit radial normal by the affine field $(x-a_i)/r_i$. This is the form needed in the tensor estimate.
\begin{lemma}\label{lem:improved}
There is a constant $C$, independent of $i$, 
such that
\begin{equation}\label{eq:improved}
 \int_{\Sigma_i}\left|\nu-\frac{x-a_i}{r_i}\right|^2\dd S\leq C\Delta_i.
\end{equation}
\end{lemma}
\begin{proof}
Set $
B_i=B_{r_i}(a_i),\quad
f_i=|x-a_i|,\quad
e_i=(x-a_i)/f_i$.
Note
\[
\left|\nu-\frac{x-a_i}{r_i}\right|^2
=\frac{f_i}{r_i}|\nu-e_i|^2
 +\frac{(f_i-r_i)^2}{r_i^2}
\]
 By
Lemma~\ref{lem:FJ} and Proposition~\ref{prop:diameter},
\begin{equation}\label{eq:double control}
   \int_{\Sigma_i}|\nu-e_i|^2\,dS\le C\Delta_i,
\qquad
f_i\le Cr_i \quad\text{on }E_i\cup B_i. 
\end{equation}
Therefore, it suffices to prove
\[
\int_{\Sigma_i}(f_i-r_i)^2\,dS\le Cr_i^2\Delta_i.
\]

Since $\operatorname{div}e_i=(n-1)f_i^{-1}$, the divergence
theorem gives
\[
\begin{aligned}
\frac12\int_{\Sigma_i}|\nu-e_i|^2\,dS
&=\int_{\Sigma_i}(1-\langle \nu,e_i\rangle)d S\\
&=p_i-(n-1)\int_{E_i}f_i^{-1}\,dx\\
&=\Delta_i+(n-1)
\left(\int_{B_i}f_i^{-1}\,dx-\int_{E_i}f_i^{-1}\,dx\right),
\end{aligned}
\]
where we have used $(n-1)\int_{B_i}f^{-1}_idx=\omega_{n-1}r^{n-1}_i$. Combining this with \eqref{eq:double control},
we obtain
\begin{equation}\label{eq:f^{-1}}
    \int_{B_i}f_i^{-1}\,dx-\int_{E_i}f_i^{-1}\,dx\leq C\Delta_i.
\end{equation}
Using $|E_i|=|B_i|$ and subtracting the constant $r_i^{-1}$,
we obtain
\begin{equation}\label{eq:difference by delta}
\begin{split}
\int_{E_i\triangle B_i}|f_i^{-1}-r_i^{-1}|\,dx
&=\int_{B_i\setminus E_i}(f_i^{-1}-r_i^{-1})\,dx
 +\int_{E_i\setminus B_i}(r_i^{-1}-f_i^{-1})\,dx\\
&=\int_{B_i}f_i^{-1}\,dx-\int_{E_i}f_i^{-1}\,dx
\le C\Delta_i.
\end{split}
\end{equation}
To transfer this estimate to the boundary, consider 
$W_i=(f_i-r_i)^2e_i$.
Then
\[
\operatorname{div}W_i
=2(f_i-r_i)+(n-1)\frac{(f_i-r_i)^2}{f_i}.
\]
Since $f_i\le Cr_i$ on $E_i\cup B_i$,
\[
|\operatorname{div}W_i|
\le Cr_i^2|f_i^{-1}-r_i^{-1}|.
\]
Moreover, $W_i=0$ on $\partial B_i$, so
$\int_{B_i}\operatorname{div}W_i\,dx=0$. Consequently,
\[
\begin{aligned}
\int_{\Sigma_i}(f_i-r_i)^2\,dS
&=\int_{\Sigma_i}W_i\cdot\nu\,dS
 +\frac12\int_{\Sigma_i}(f_i-r_i)^2|\nu-e_i|^2\,dS\\
&\le
 \int_{E_i}\operatorname{div}W_i\,dx
 -\int_{B_i}\operatorname{div}W_i\,dx
 +Cr_i^2\Delta_i\\
&\le
 \int_{E_i\triangle B_i}|\operatorname{div}W_i|\,dx
 +Cr_i^2\Delta_i\\
&\le Cr_i^2\Delta_i,
\end{aligned}
\]
where we have used \eqref{eq:double control} in the second line and \eqref{eq:difference by delta} in the last line. This proves the assertion.

The applications of the divergence theorem are justified by
cutting off the radial fields in $B_\varepsilon(a_i)$ and letting
$\varepsilon\downarrow0$. The resulting volume error terms are
$O(\varepsilon^{n-1})$ for $e_i$ and
$O(r_i^2\varepsilon^{n-1})$ for $W_i$.
\end{proof}

\section{The isoperimetric deficit of large isoperimetric regions}
We now estimate the isoperimetric deficit of $E_i$ and identify the term that detects the ADM mass. 

\begin{lemma}\label{lem:expansion}
With the notation of Section~3,
\begin{equation}\label{eq:expansion}
 F_{\tilde g}(E_i)=-\frac{r_i}{n-1}\Delta_i+\F_{E_i}(\sigma)
 +O(r_i^{n-2\beta}).
\end{equation}
Moreover, $F_g(\Omega_i)=F_{\tilde g}(E_i)+O(r_i)$.
\end{lemma}
\begin{proof}
First, the volume and area expansions give
\begin{align}\label{eq:volume-second}
 |E_i|_{\tilde g}
 &=|E_i|+\frac12\int_{E_i}\tr\sigma\dd x+\int_{E_i}O(|\sigma|^2)\dd x\notag\\
 &=\frac{\om}{n}r_i^n+\frac12\int_{E_i}\tr\sigma\dd x+O(r_i^{n-2\beta}),
\end{align}
and
\begin{align}\label{eq:area-second}
 P_{\tilde g}(E_i)
 &=p_i+\frac12\int_{\Sigma_i}(\tr\sigma-\sigma(\nu,\nu))\dd S
    +O(r_i^{n-1-2\beta})\notag\\
 &=P_{0,i}+\Delta_i+b_i+O(r_i^{n-1-2\beta}),
\end{align}
where
\[
 P_{0,i}=\omega_{n-1}r_i^{n-1},\qquad
 b_i=\frac12\int_{\Sigma_i}(\tr\sigma-\sigma(\nu,\nu))\dd S.
\]
Lemma~\ref{lem:decay} gives $|b_i|\leq Cr_i^{n-1-\beta}$; the same bound for $\Delta_i$ follows from Lemma~\ref{lem:delta}. Consequently, with $d_i=P_{\tilde g}(E_i)-P_{0,i}$,
\[
 d_i=O(r_i^{n-1-\beta}),\qquad d_i/P_{0,i}=O(r_i^{-\beta})\to0.
\]
For $\Phi(P)=n^{-1}\om^{-1/(n-1)}P^{n/(n-1)}$, Taylor's theorem at $P_{0,i}$ yields
\begin{align*}
 \Phi(P_{\tilde g}(E_i))
 &=\Phi(P_{0,i})+\Phi'(P_{0,i})d_i+O(r_i^{2-n}d_i^2)\\
 &=\frac{\om}{n}r_i^n+\frac{r_i}{n-1}(\Delta_i+b_i)
   +O(r_i^{n-2\beta}).
\end{align*}
Subtracting from~\eqref{eq:volume-second}, we obtain
\begin{align*}
 F_{\tilde g}(E_i)
 &=-\frac{r_i}{n-1}\Delta_i
 +\frac12\int_{E_i}\tr\sigma\dd x\\
 &\qquad-\frac{r_i}{2(n-1)}\int_{\Sigma_i}(\tr\sigma-\sigma(\nu,\nu))\dd S
 +O(r_i^{n-2\beta}),
\end{align*}
which is~\eqref{eq:expansion}. The last assertion follows from ~\eqref{eq:core-errors} and Taylor's theorem.
\end{proof}
Motivated  by Bartnik's \cite{Bar86} use of harmonic coordinates on asymptotically flat manifolds and Corvino's \cite{Cor07} work on the York decomposition, we impose a linearized harmonic gauge condition on the tensor entering the linear functional
$\F_E$. 
\begin{lemma}\label{lem:linear-gauge}
There is a smooth vector field $X$ on $\R^n$ such that, with
$h=\sigma-\mathcal L_X\delta$ and $q=\tr h$,
\begin{equation}\label{eq:V-harmonic}
 \diver h=\tfrac12Dq,\qquad \rho=-\frac{1}{2}\Delta q.
\end{equation}
Moreover,
\begin{equation}\label{eq:X-decay}
 (1+|x|)^{-1}|X|+|DX|+|h|\le C(1+|x|)^{-\beta}.
\end{equation}
\end{lemma}
\begin{proof}
Set 
\[
Y=\diver\sigma-\tfrac12D\tr\sigma,\quad
\Gamma(x)=|x|^{2-n}/((n-2)\om),\quad X=-\Gamma*Y
\]
Then $\Delta X=Y$. The elliptic
regularity gives smoothness of $X$ and the decay estimates ~\eqref{eq:X-decay}.  
Using $(\mathcal L_X\delta)_{ij}=\partial_iX_j+\partial_jX_i$, we have
\begin{equation}\label{eq:trace Lie}
  \diver(\mathcal L_X\delta)=\Delta X+D\diver X,\qquad
 \tr(\mathcal L_X\delta)=2\diver X.  
\end{equation}
Thus,
\[\diver h=\diver \sigma-\diver(\mathcal L_X\delta)=Y-\Delta X+\frac{1}{2}D(\tr \sigma-2\diver X)=\frac12 Dq.
\]
It follows that
\[
\Sc(h)=\diver\diver h-\Delta \tr h=-\frac{1}{2}\Delta q.
\]
Commuting Euclidean derivatives yields
\[
\Sc(\mathcal L_X\delta)
=-2\Delta(\operatorname{div}X)+\partial_i\partial_j
  (\partial_iX_j+\partial_jX_i)
=0.
\]
Combining the two equalities above gives
\[
\rho=\Sc(\sigma)=\Sc(h+\mathcal L_X\delta)=-\frac12\Delta q,
\]
which completes the proof.
\end{proof}

\begin{lemma}\label{lem:pure-gauge}
\begin{equation}\label{eq:gauge}
 \F_{E_i}(\mathcal L_X\delta)=o(r_i^2).
\end{equation}
\end{lemma}
\begin{proof}
By \eqref{eq:trace Lie}
\[
 \tr(\mathcal L_X\delta)-(\mathcal L_X\delta)(\nu,\nu)=2\diver_T X.
\]
Then
\begin{equation}
    \begin{split}
       \mathcal{F}_{E_i}(\mathcal L_X\delta)
       &=\int_{E_i}\diver X dx
- \frac{r_i}{n-1}\int_{\Sigma_i}\diver_TX\dd S\\
&=\int_{E_i}\diver_{\tilde{g}}X dV_{\tilde{g}}
- \frac{r_i}{n-1}\int_{\Sigma_i}\diver _{T,\tilde{g}} Xd\mu_{\tilde{g}}\\
&+O(1)\int_{E_i}(|DX||\sigma|+|\partial\sigma||X|) \dd x
+O(r_i)\int_{\Sigma_i}(|DX||\sigma|+|\partial\sigma||X|)dS.\\
    \end{split}
\end{equation}
Note that
\[
|\sigma||DX|+|D\sigma||X|\leq C(1+|x|)^{-2\beta}.
\]
Then by \eqref{eq:decay},
\begin{equation}\label{eq:Lie}
    \begin{split}
        \mathcal{F}_{E_i}(\mathcal L_X\delta)
       &=\int_{E_i}\diver_{\tilde{g}} X dV_{\tilde{g}}
- \frac{r_i}{n-1}\int_{\Sigma_i}\diver_{T,\tilde{g}}Xd\mu_{\tilde{g}}+O(r_i^{n-2\beta})\\
&=\int_{\Omega_i} \diver_g(\eta X) dV_g
- \frac{r_i}{n-1}\int_{\partial^*\Omega_i}\diver_{T,g}(\eta X)d\mu_g+O(r_i^{n-2\beta})+O(r_i)\\
&=(1- \frac{r_i H_i}{n-1})\int_{\partial^*\Omega_i}g(\eta X,\nu_g)d\mu_g+O(r_i^{n-2\beta})+O(r_i),
\end{split}
\end{equation}
where  $0\leq\eta\leq1$ satisfying $\eta=0$ in $B^M_1$ and $\eta=1$ outside $B^M_2$ and we have used the first variation formula in the third line.
Note $|X|\leq C(1+|x|)^{1-\beta}$.
Using \eqref{eq:decay} and \eqref{eq:H}  yields
\begin{equation}\label{eq:X,H}
   \left|\int_{\partial^*\Omega_i}g(\eta X,\nu_g)\,d\mu_g\right|
 \le Cr_i^{n-\beta},
 \qquad
 1-\frac{r_iH_i}{n-1}=O(r_i^{-\beta}).  
\end{equation}
Substituting \eqref{eq:X,H} into \eqref{eq:Lie} gives the desired estimate.
\end{proof}
We now express the remaining term as a flux.
\begin{proposition}\label{prop:flux-identity}
Let $E\subset\R^n$ be a bounded set of finite perimeter with
$|E|=\om r^n/n$, let $a\in\R^n$, and set $y=x-a$. Then
\begin{equation}\label{eq:flux-identity}
\begin{split}
 \mathcal F_E(h)
 ={}&\frac1{2(n-1)}\int_E y\cdot
       \left(\diver h-Dq\right)\,dx\\
 &+\frac1{2(n-1)}\int_{\partial^*E}
 \left[h(r\nu-y,\nu)+q(y\cdot\nu-r)\right]dS.
\end{split}
\end{equation}
\end{proposition}
\begin{proof}
By the definition of $\mathcal F_E$,
\begin{equation}\label{eq:F_E(h)}
  \mathcal F_E(h)
 =\frac12\int_Eq\,dx
 +\frac1{2(n-1)}\int_{\partial^*E}
       \bigl(h(r\nu,\nu)-rq\bigr)dS.  
\end{equation}
Let $W$ be a  vector field given by
$W_j=h_{ij}y^i-qy_j$. Then 
\[
 \diver W
 =y\cdot(\diver h-Dq)-(n-1)q.
\]
The divergence theorem therefore gives
\begin{equation}\label{eq:flux-divergence}
 \int_{\partial^*E}
 \bigl(h(y,\nu)-q\,y\cdot\nu\bigr)dS
 =\int_E\left[y\cdot(\diver h-Dq)-(n-1)q\right]dx.
\end{equation}
Combining \eqref{eq:F_E(h)} and
\eqref{eq:flux-divergence} yields~\eqref{eq:flux-identity}.
\end{proof}

We next compare the flux over $E_i$ with the corresponding flux over
its optimal comparison ball.

\begin{lemma}\label{lem:harmonic-flux}
For every $\varepsilon>0$,
\begin{equation}\label{eq:harmonic-flux-estimate}
 \begin{split}
 \mathcal F_{E_i}(\sigma)
 \leq{}&\frac1{4(n-1)}
   \int_{B_i}(r_i^2-|x-a_i|^2)\rho(x)\,dx
 +\varepsilon r_i\Delta_i+o(r_i^2).
 \end{split}
\end{equation}
\end{lemma}
\begin{proof}
Write $y_i=x-a_i$ and $B_i=B_{r_i}(a_i)$. By
Proposition~\ref{prop:flux-identity} and~\eqref{eq:V-harmonic},
\begin{equation}\label{eq:flux-split}
 \mathcal F_{E_i}(h)
 =-\frac1{4(n-1)}\int_{E_i}y_i\cdot Dq\,dx
   +\mathcal R_i,
\end{equation}
where
\[
 \mathcal R_i=\frac1{2(n-1)}\int_{\Sigma_i}
 \left[h(r_i\nu-y_i,\nu)
       +q(y_i\cdot\nu-r_i)\right]dS.
\]

\emph{Step 1: The boundary error.}
Since
\[
 |r_i\nu-y_i|=r_i\left|\nu-\frac{y_i}{r_i}\right|,
 \qquad
 |y_i\cdot\nu-r_i|
 \leq r_i\left|\nu-\frac{y_i}{r_i}\right|,
\]
we obtain, using $|q|+|h|\leq C(1+|x|)^{-\beta}$,
\begin{align*}
 |\mathcal R_i|
 &\leq Cr_i
 \left(\int_{\Sigma_i}(1+|x|)^{-2\beta}dS\right)^{1/2}
 \left(\int_{\Sigma_i}
       \left|\nu-\frac{y_i}{r_i}\right|^2dS\right)^{1/2}\\
 &\leq Cr_i^{\frac{n+1-2\beta}{2}}\Delta_i^{1/2}\\
 &\leq \varepsilon r_i\Delta_i
       +C_\varepsilon r_i^{n-2\beta}.
\end{align*}
Here we used Lemmas~\ref{lem:decay} and~\ref{lem:improved},
and Young's inequality. The exponent restrictions on $\beta$ ensure
that $2\beta<n-1$.
Combining~\eqref{eq:flux-split} with Lemma~\ref{lem:pure-gauge} 
using the linearity of $\F_{E_i}$, we obtain
\begin{equation}\label{eq:flux-before-ball}
 \mathcal F_{E_i}(\sigma)
 \leq-\frac1{4(n-1)}\int_{E_i}y_i\cdot Dq\,dx
   +\varepsilon r_i\Delta_i
   +O_\varepsilon(r_i^{n-2\beta}+r_i).
\end{equation}

\emph{Step 2: Replacing $E_i$ by $B_i$.}
 Let
$\Gamma(x)=((n-2)\omega_{n-1})^{-1}|x|^{2-n}$ be the
fundamental solution of $-\Delta$ on $\R^n$.
By \eqref{eq:V-harmonic}, we have $-\Delta q=2\rho$.
We claim that
\[
q=2\Gamma*\rho.
\]
Indeed, $\rho\in L^1(\R^n)$ by \eqref{eq:rho}, and the
asymptotic decay of $\sigma$ implies that $\rho$ is bounded
and tends to zero at infinity. Thus the Newtonian potential
\[
v(x):=2\int_{\R^n}\Gamma(x-z)\rho(z)\,dz
\]
is well defined and satisfies $-\Delta v=2\rho$ in the
distributional sense.
The standard
estimates for the Newtonian potential imply that
$v(x)\to0$ as $|x|\to\infty$.
On the other hand, \eqref{eq:X-decay} gives
$q(x)=O((1+|x|)^{-\beta})$, so $q(x)\to0$ as well.
Consequently, $w:=q-v$ is harmonic on all of $\R^n$ and
tends to zero at infinity. Liouville's theorem therefore
implies $w=0$, proving the claim.

Since $D\Gamma$ is locally integrable, differentiation of
the potential also yields
\[
q=2\Gamma*\rho,
\qquad
Dq=2D\Gamma*\rho.
\]
 Thus, for every measurable
set $D$ of finite volume, Tonelli's theorem and the rearrangement
estimate give
\begin{equation}\label{eq:Dq}
 \int_D|Dq|\,dx \leq C|\rho\|_{L^1}\sup_{z\in\R^n}\int_D|x-z|^{1-n}\,dx
 \leq C|D|^{1/n}\|\rho\|_{L^1}.   
\end{equation}
Set $D_i=E_i\triangle B_i$. By~\eqref{eq:FJ},
$|D_i|=o(r_i^n)$. Moreover, Proposition~\ref{prop:diameter}
implies $|x-a_i|\leq Cr_i$ on $D_i$.
Applying \eqref{eq:Dq} with $D=D_i$ yields
\begin{align*}
 \left|\int_{E_i}y_i\cdot Dq\,dx
       -\int_{B_i}y_i\cdot Dq\,dx\right|
 &\leq Cr_i\int_{D_i}|Dq|\,dx\\
 &\leq Cr_i|D_i|^{1/n}\|\rho\|_{L^1}
 =o(r_i^2).
\end{align*}

\emph{Step 3: The ball potential identity.}
Since $-\Delta q=2\rho$ and
$f_i=r_i^2-|x-a_i|^2$ vanishes on $\partial B_i$, integration by
parts gives
\begin{equation}\label{eq:ball-potential-identity}
 -\int_{B_i}(x-a_i)\cdot Dq\,dx
 =\int_{B_i}(r_i^2-|x-a_i|^2)\rho(x)\,dx.
\end{equation}
Substituting the preceding comparison and~\eqref{eq:ball-potential-identity}
into~\eqref{eq:flux-before-ball}, and using
$n-2\beta<2$, proves~\eqref{eq:harmonic-flux-estimate}.
\end{proof}

We can now absorb the normal error into the negative perimeter-excess
term in Lemma~\ref{lem:expansion}.
\begin{proposition}\label{prop:coercive}
For all sufficiently large $i$,
\begin{equation}\label{eq:coercive}
\begin{split}
 \frac{F_g(\Omega_i)}{r_i^2}+\frac{\Delta_i}{nr_i}
 \leq{}&\frac1{4(n-1)}\int_{\R^n}
 \left(1-\frac{|x-a_i|^2}{r_i^2}\right)_+
 \rho(x)\,dx+o(1).
\end{split}
\end{equation}
\end{proposition}
\begin{proof}
Combining Lemma~\ref{lem:expansion} with 
Lemma~\ref{lem:harmonic-flux}, we obtain
\[
\begin{split}
 F_g(\Omega_i)
 \leq{}&-\left(\frac1{n-1}-\varepsilon\right)r_i\Delta_i
 +\frac1{4(n-1)}\int_{B_i}
       (r_i^2-|x-a_i|^2)\rho(x)\,dx\\
 &+o(r_i^2)+O_\varepsilon(r_i^{n-2\beta})+O(r_i).
\end{split}
\]
Note $n-2\beta<2$. Then choosing $\varepsilon=1/(n(n-1))$
and extending the weighted integral by zero outside
$B_i$ give~\eqref{eq:coercive}.
\end{proof}

\section{Proofs of the main theorems}
We first show that the comparison centers cannot escape faster than the volume radii.
\begin{proposition}\label{prop:no-fast-drift}
There is a constant $C$, independent of $i$, such that $|a_i|\leq Cr_i$.
\end{proposition}
\begin{proof}
We first record a lower bound that will also be used in the next proposition. Let $s_i=(nV_i/\om)^{1/n}$, so $s_i/r_i\to1$. Choose a centered coordinate ball $B_{R_i}^M$ with $g$-volume $V_i$. Since $\Omega_i$ is isoperimetric and $\Phi(P)=n^{-1}\om^{-1/(n-1)}P^{n/(n-1)}$ is increasing,
\[
 F_g(\Omega_i)=V_i-\Phi(P_g(\Omega_i))
 \geq V_i-\Phi(P_g(B_{R_i}^M))=F_g(B_{R_i}^M).
\]
Note that $R_i/r_i\to1$. Then by Corollary~\ref{cor:balls}, we have
\begin{equation}\label{eq:lower-F}
 \liminf_{i\to\infty}\frac{F_g(\Omega_i)}{r_i^2}
 \geq\frac{\om}{2}\mADM>0.
\end{equation}
Suppose, for contradiction, that the sequence $|a_i|/r_i$ is unbounded.
After passing to a subsequence, we may assume that $|a_i|/r_i\to\infty$.
For every fixed $x\in\R^n$,
\[
 \left(1-\frac{|x-a_i|^2}{r_i^2}\right)_+\longrightarrow0.
\]
Since the weights are bounded by one and $\rho\in L^1(\R^n)$,
dominated convergence gives
\[
 \int_{\R^n}
 \left(1-\frac{|x-a_i|^2}{r_i^2}\right)_+
 \rho(x)\,dx\longrightarrow0.
\]
Together with $\Delta_i\geq0$, the coercive estimate
\eqref{eq:coercive} yields
\[
 \limsup_i\frac{F_g(\Omega_i)}{r_i^2}\leq0,
\]
contradicting~\eqref{eq:lower-F}. This proves the assertion.
\end{proof}

\begin{proposition}\label{prop:centering}
For every sequence under consideration,
\begin{equation}\label{eq:centering}
 \frac{a_i}{r_i}\to0,\qquad
 \frac{F_g(\Omega_i)}{r_i^2}\to\frac{\om}{2}\mADM,\qquad
 \frac{\Delta_i}{r_i}\to0.
\end{equation}
\end{proposition}
\begin{proof}
By Proposition~\ref{prop:no-fast-drift}, we can take a subsequence (still denoted by $i$) such that $a_i/r_i\to\xi$. For any  fixed $x\in\mathbb{R}^n$,
\[
\left(1-\frac{|x-a_i|^2}{r_i^2}\right)_+\to(1-|\xi|^2)_+
\]
Dominated convergence in~\eqref{eq:coercive} and
\eqref{eq:rho} give, with $c_m=\om\mADM/2>0$,
\begin{equation}\label{eq:center-upper}
 \limsup_i\left(\frac{F_g(\Omega_i)}{r_i^2}+\frac{\Delta_i}{nr_i}\right)
 \leq c_m(1-|\xi|^2)_+.
\end{equation}
Equation~\eqref{eq:lower-F} and $\Delta_i\geq0$ force $\xi=0$. Every convergent subsequence of the bounded sequence $a_i/r_i$ has this limit, proving its convergence to zero.

With $\xi=0$, the same inequalities combined with \eqref{eq:lower-F} give
\[
 c_m\leq\liminf_i\frac{F_g(\Omega_i)}{r_i^2}
 \leq\limsup_i\frac{F_g(\Omega_i)}{r_i^2}\leq c_m.
\]
Returning to \eqref{eq:center-upper}, we obtain
\[
 0\le\limsup_i\frac{\Delta_i}{nr_i}
 \le\limsup_i\left(
       \frac{F_g(\Omega_i)}{r_i^2}+\frac{\Delta_i}{nr_i}
     \right)
   -\liminf_i\frac{F_g(\Omega_i)}{r_i^2}
 \le0.
\]
This proves \eqref{eq:centering}. 
\end{proof}

\begin{proof}[Proof of Theorem~\ref{thm:mass}]
The preceding estimates imply
\[
 P_g(\Omega_i)=\omega_{n-1}r_i^{n-1}(1+o(1)).
\]
Therefore the normalization~\eqref{eq:quasilocal} and Proposition~\ref{prop:centering} give
\[
 \miso(\Omega_i)
 =\frac2{\om}\left(\frac{\om}{P_g(\Omega_i)}\right)^{2/(n-1)}F_g(\Omega_i)
 \longrightarrow\mADM.
\]
This holds for every sequence of isoperimetric regions with volume tending to infinity.
For any bounded finite-perimeter exhaustion $\{D_i\}$, choose,for large $i$, an isoperimetric region $\Omega_i$ with
$|\Omega_i|_g=|D_i|_g$.
Since quasi-local isoperimetric mass decreases with perimeter
at fixed volume, we have
\[
 \miso(D_i)\leq\miso(\Omega_i)\longrightarrow\mADM.
\]
Together with Corollary~\ref{cor:balls}, this proves the theorem.
\end{proof}
\begin{proof}[Proof of Theorem~\ref{thm:isoperi}]
Let $\{\Omega_i\}$ be any sequence of isoperimetric regions with
$V_i=|\Omega_i|_g\to\infty$.

\emph{Step 1: Graphical convergence.}
By \eqref{eq:centering} and the regularity argument following
Proposition~\ref{prop:diameter}, the rescaled boundary
 on
$\{1/2<|y|<2\}$ consists of a single $C^{2,\alpha}$ graph
over $\mathbb S^{n-1}$ for all sufficiently large $i$ and there exists no additional boundary
on the annulus $\{1/2<|y|<2\}$.
Then, for all sufficiently large i, $\partial\Omega_i$
contains a smooth component $\Gamma_i$, which  can be represented by
\begin{equation}\label{eq:global-graph}
\Gamma_i
=\{r_i(1+f_i(\theta))\theta:\theta\in\mathbb S^{n-1}\},
\qquad
\|f_i\|_{C^{2,\alpha}}\longrightarrow0.
\end{equation}
Let $G_i$ be the bounded region enclosed by $\Gamma_i$.

\emph{Step 2: Excluding the remaining boundary.}
 By Proposition~\ref{prop:component}, $\Omega_i$ is connected, thus,  $\Omega_i\subset G_i$ up to a null set.
Since $(M,g)$ is asymptotically flat,
the isoperimetric profile $A(V)$ is locally Lipschitz, hence differentiable almost everywhere on $(0,\infty)$
by~\cite[Corollary 3.5]{ABFP22}. 
 At every sufficiently large volume where $A(V)$ is
differentiable, first variation gives $A'(V)=H_V>0$.
Thus, for $V_2>V_1$ sufficiently large,
\[
 A(V_2)-A(V_1)=\int_{V_1}^{V_2}A'(V)\,dV>0.
\]
Thus, $A$ is strictly increasing for sufficiently large volumes.
If $|G_i\setminus\Omega_i|_g>0$, then
\[
A(V_i)
<A(|G_i|_g)
\leq P_g(G_i)
\leq P_g(\Omega_i)
=A(V_i),
\]
a contradiction. Thus, $\Omega_i=G_i$ up to a null set, and
$\Gamma_i$ is its entire boundary.

\emph{Step 3: Local uniqueness.}
Choose $\lambda_i$ by the volume normalization
of~\cite[Proposition 17]{EK26a}, and adjust the center by the
implicit function theorem so that the graph function is orthogonal
to the first spherical harmonics. By \eqref{eq:global-graph},
we may write
\[
\lambda_i^{-1}\Gamma_i
=\{\xi_i+(1+u_i(\theta))\theta:\theta\in\mathbb S^{n-1}\},
\]
where
\[
\frac{\lambda_i}{r_i}\to1,\qquad
\xi_i\to0,\qquad
u_i\perp\Lambda_1,\qquad
\|u_i\|_{C^{2,\alpha}}\to0.
\]
The above normalization and the CMC condition allow us to apply
\cite[Proposition 17 and Lemma 19]{EK26a}, obtaining
\[
\Gamma_i=\Sigma_{\xi_i,\lambda_i},
\qquad
DG_{\lambda_i}(\xi_i)=0.
\]
Since $\mADM>0$, \cite[Lemma 21]{EK26a} gives strict convexity
of $G_{\lambda_i}$ on $B_{1/2}(0)$ for all sufficiently large $i$.
Thus $\xi_i$ coincides with the unique critical point
$\xi(\lambda_i)$ defining the canonical leaf, and
$\Gamma_i=\Sigma_{\xi(\lambda_i),\lambda_i}$.
As the sequence is arbitrary, Theorem~\ref{thm:existence},
together with the strict monotonicity of the volume enclosed by
the canonical leaves, yields uniqueness for all sufficiently large volumes.
\end{proof}
\appendix
\section{Isoperimetric mass in asymptotically flat manifolds}\label{app:mass}
\begin{definition}[Huisken]
Let $(M^3,g)$ be asymptotically flat, and let $\Omega\subset M$ be a bounded region with finite-perimeter. Its quasi-local isoperimetric mass is
\[
 \miso(\Omega)=\frac2{P_g(\Omega)}
 \left(|\Omega|_g-\frac{P_g(\Omega)^{3/2}}{6\sqrt\pi}\right).
\]
The global isoperimetric mass is
\[
 \miso(M,g)=\sup_{\{D_i\}}\limsup_{i\to\infty}\miso(D_i),
\]
where the supremum is over increasing bounded finite-perimeter exhaustions of $M$.
\end{definition}

The centered-coordinate-ball calculation follows from an observation of Fan, Miao, Shi, and Tam~\cite{FST}.
In particular, in the smooth asymptotically flat setting in which the ADM mass is defined,
\[
 \mADM\leq\miso(M,g).
\]
The opposite inequality was conjectured by Huisken~\cite{Hui06,Hui09} and established by Jauregui and Lee~\cite{JL}. An alternative proof appears in our joint work with
  Chodosh, Eichmair, and Shi~\cite{CESY}.
Both proofs use the Hawking-mass estimates arising from
Huisken and Ilmanen's weak inverse mean curvature
flow~\cite{HI}.
\begin{theorem}[Three-dimensional mass comparison]
Let $(M^3,g)$ be an asymptotically flat manifold with  decay rate $\tau>1/2$ and  nonnegative scalar curvature. Then
\[
 \miso(M,g)=\mADM.
\]
\end{theorem}

The accompanying uniform isoperimetric estimate is the following sharp isoperimetric inequality, see~\cite{CESY}.

\begin{theorem}\label{thm:sharp-3d}
Under the hypotheses of the preceding theorem, bounded finite-perimeter regions satisfy
\begin{equation}\label{eq:sharp-3d}
 |\Omega|_g\leq\frac{P_g(\Omega)^{3/2}}{6\sqrt\pi}
 +\frac{\mADM}{2}P_g(\Omega)+o(P_g(\Omega))
 \quad\text{as }|\Omega|_g\to\infty.
\end{equation}
The error is uniform over such regions.
\end{theorem}

In the notation of~\eqref{eq:def-F}, the higher-dimensional normalization takes the following form. It is recorded by Jauregui~\cite{Jau}.

\begin{definition}
For a bounded finite-perimeter region with positive perimeter, set
\begin{equation}\label{eq:quasilocal}
 \miso(\Omega)=\frac2{\om}\left(\frac{\om}{P_g(\Omega)}\right)^{2/(n-1)}F_g(\Omega).
\end{equation}
Define
\begin{equation}\label{eq:global-mass}
 \miso(M,g)=\sup_{\{D_i\}}\limsup_{i\to\infty}\miso(D_i),
\end{equation}
with the same exhaustion convention as above.
\end{definition}

\begin{remark}

For $n=3$, $\om=4\pi$, and~\eqref{eq:quasilocal} reduces exactly to Huisken's formula. In the positive-mass Schwarzschild model, with the usual convention for regions containing the horizon, the isoperimetric comparison of Bray and Morgan~\cite{BM} gives the same mass normalization and $\miso=\mADM$.
\end{remark}
\section{Local area bounds and weighted integral estimates}
Let $E_i$ be a sequence of bounded regions given by \eqref{eq:coordinate-region} and $\Sigma_i=\partial^*E_i$. Following \cite{EK26a}, we derive a local area bound for $\Sigma_i$.
\begin{lemma}\label{lem:local area bound}
    There is a constant $C$, independent of $i, y$, and $s$, such that 
    \begin{equation}\label{eq:area-growth}
 \HH^{n-1}(\Sigma_i\cap B_s(y))\leq C s^{n-1}.
\end{equation}
\end{lemma}
\begin{proof}
By~\eqref{eq:coordinate-region}, $E_i$ agrees with $\Omega_i\setminus \overline{B^M_{R_0}} $ outside
$\overline{B^M_{R_0}}$, while inside $B^M_{R_0}$ it is either full 
or empty. Hence any additional boundary lies on $\partial B_{R_0}(0)$. The spherical cap satisfies $\mathcal{H}^{n-1}\bigl(\partial B_{R_0}(0)\cap B_s(y)\bigr)
    \leq C s^{n-1}$. For $0\leq t\leq s$, set
\[
    D_t:=B_t(y)\cap\{|x|>R_0\},\ \ D_0:=\varnothing,
    \ \ A_i(s):=P_g(\Omega_i;D_s)
      =\mathcal H_g^{n-1}(\partial^*\Omega_i\cap D_s),
\] 
    then by the  uniform equivalence of  $g$ and the Euclidean metric  in $M\setminus B^M_{R_0}$, we only need to show $A_i(s)\leq C s^{n-1}$.
    
For fixed $i$, $y\in\mathbb R^n$, and $s>0$,
 since
$0\leq|\Omega_i\cap D_s|_g\leq |D_s|_g$, there exists $\rho\in[0,s]$
such that
    $|D_\rho|_g=|\Omega_i\cap D_s|_g$.
Define $F=(\Omega_i\setminus D_s)\cup D_\rho$. Note
$\Omega_i\cap B^M_{R_0}$ is contained in $\Omega_i\setminus D_s$. Since
$D_\rho\subset D_s$, we have
\[
    |F|_g
    =|\Omega_i|_g-|\Omega_i\cap D_s|_g+|D_\rho|_g
    =|\Omega_i|_g.
\]
We first bound $P_g(D_t)$. For $\varepsilon>0$, let
\[
    D_t^\varepsilon
    :=B_t(y)\cap\{|x|>R_0+\varepsilon\}.
\]
Its boundary consists of a portion of $\partial B_t(y)$
and a cap of $\partial B_{R_0+\varepsilon}(0)$ inside $\overline{B_t(y)}$.
Each of them has Euclidean area at most $C_n t^{n-1}$. Note $g$ and the Euclidean metric are uniformly equivalent in $M\setminus K$, then we have   $P_g(D_t^\varepsilon)\leq Ct^{n-1}$ uniformly in $\varepsilon$.
As $D_t^\varepsilon\uparrow D_t$ when $\varepsilon\downarrow0$, lower
semicontinuity of perimeter yields
    \[
P_g(D_t)
\leq \liminf_{\varepsilon\downarrow0}P_g(D_t^\varepsilon)
\leq Ct^{n-1}.
\]
By removing $D_s$, we delete the original boundary of area $A_i(s)$ and create
a cut of perimeter at most $P_g(D_s)$. Adding $D_\rho$ contributes at
most $P_g(D_\rho)$. Thus, by the isoperimetric property of $\Omega_i$,
\[
    P_g(\Omega_i)\leq P_g(F)
    \leq P_g(\Omega_i)-A_i(s)+P_g(D_s)+P_g(D_\rho).
\]
Using $\rho\leq s$ gives
\[
    A_i(s)\leq P_g(D_s)+P_g(D_\rho)
      \leq C\bigl(s^{n-1}+\rho^{n-1}\bigr)
      \leq C s^{n-1},
\]
which gives the desired estimate.
\end{proof}
\begin{lemma}\label{lem:decay}
For every $y\in\R^n$,
\begin{equation}\label{eq:decay}
    \begin{split}
   \int_{E_i}|x-y|^{-a}\dd x&\leq C_ar_i^{n-a},\ \ \ 0<a<n,\\
 \int_{\Sigma_i}|x-y|^{-a}\dd S&
 \leq C_ar_i^{n-1-a},0<a<n-1.     
    \end{split}
\end{equation}
The constants are independent of $i$ and $y$.
\end{lemma}
\begin{proof}
Fix $y\in\mathbb R^n$. For $a>0$ and $x\neq y$, we have
\[
    |x-y|^{-a}
    =a\int_{|x-y|}^{\infty}t^{-a-1}\,dt.
\]
Then for any positive Borel measure $\mu$, by Tonelli's
theorem we have
\begin{equation}\label{eq:weighted-ball-integral}
    \begin{aligned}
    \int_{\mathbb R^n}|x-y|^{-a}\,d\mu(x)
    &=a\int_{\mathbb R^n}
        \int_{|x-y|}^{\infty}t^{-a-1}\,dt\,d\mu(x)\\
    &=a\int_0^\infty t^{-a-1}\mu(B_t(y))\,dt.
    \end{aligned}
\end{equation}

We first apply~\eqref{eq:weighted-ball-integral}
to Lebesgue measure restricted to $E_i$ to give the volume integral. Since
    $|E_i\cap B_t(y)|
    \leq \min\{C t^n,\,C r_i^n\}$
and $0<a<n$,
we have
\[
\begin{aligned}
    \int_{E_i}|x-y|^{-a}\,dx
    &\leq C_a\int_0^{r_i}t^{n-a-1}\,dt
       +C_a r_i^n\int_{r_i}^{\infty}t^{-a-1}\,dt
    \leq C_a r_i^{n-a}.
\end{aligned}
\]
For the boundary integral, we apply~\eqref{eq:weighted-ball-integral}
to $\mathcal H^{n-1}$ restricted to $\Sigma_i$. By 
    $\mathcal H^{n-1}(\Sigma_i\cap B_t(y))
    \leq C\min\{t^{n-1},\,r_i^{n-1}\}$,
 we obtain
\[
\begin{aligned}
    \int_{\Sigma_i}|x-y|^{-a}\,dS
    &\leq C_a\int_0^{r_i}t^{n-a-2}\,dt
       +C_a r_i^{n-1}\int_{r_i}^{\infty}t^{-a-1}\,dt
    \leq C_a r_i^{n-1-a}.
\end{aligned}
\]
\end{proof}
\bibliographystyle{alpha}
\bibliography{Positive}
\end{document}